\documentclass[11pt]{article}
\usepackage[margin=1in]{geometry}
\usepackage{amsmath,amssymb,amsthm}
\usepackage{enumitem}
\usepackage{microtype}
\usepackage{xcolor}
\usepackage[hidelinks]{hyperref}

\numberwithin{equation}{section}
\newtheorem{theorem}{Theorem}[section]
\newtheorem{lemma}[theorem]{Lemma}
\theoremstyle{definition}
\newtheorem{definition}[theorem]{Definition}
\newtheorem{assumption}[theorem]{Assumption}
\theoremstyle{remark}
\newtheorem{remark}[theorem]{Remark}
\newcommand{\R}{\mathbb{R}}
\newcommand{\px}{p(\cdot)}
\newcommand{\norm}[1]{\left\|#1\right\|}

\title{An energy-matrix approach for coupled $p(x)$-Laplacian \\ Dirichlet systems}
\author{Mustafa Avci\\
\small Faculty of Science and Technology, Applied Mathematics, Athabasca University, Canada\\
\small mavci@athabascau.ca (primary), avcixmustafa@gmail.com}
\date{}

\begin{document}
\maketitle

\begin{abstract}
We formulate an $n \times n$ analytical and organizational framework based on a matrix of self- and cross-interaction energies for coupled variable exponent $p(x)$-Laplacian Dirichlet systems on a bounded Lipschitz domain $\Omega \subset \R^N$. In the superquadratic regime $2 < p^- \leq p(x) \leq p^+ < \infty$ with subhomogeneous self-reaction exponents $2 \leq q_i^- \leq q_i(x) \leq q_i^+ < p^-$ and general asymmetric bounded coupling weights $\alpha_{ij} \in L^\infty(\Omega)$ with coupling exponents $1 < r_{ij}^- \leq r_{ij}(x) \leq r_{ij}^+ < p^-$, we define an $n \times n$ energy matrix $A(\mathbf{u};\mathbf{v}) = [\mathcal{E}_{ij}(u_i,v_j)]_{1 \leq i,j \leq n}$. Taking row sums under frozen cross-states $\mathbf{v}_{-i}$ yields $n$ decoupled single-component minimization problems on $W_0^{1,\px}(\Omega)$ whose minimizer sets can contain more than one element. To define a coupled operator $\Phi$ on $\big(W_0^{1,\px}(\Omega)\big)^n$, we also freeze the self-reaction in the fixed-point step. We establish existence and a priori bounds for row-wise minimizers, estimate the distance between critical points on bounded sets for sufficiently small positive reaction parameters $\lambda_i > 0$, and note the small-scale exponent gap in uniqueness. We study convergence of row minimizers and complete continuity of $\Phi$ via variable exponent modular bounds, compact embeddings, and the $(S_+)$ property of the $p(x)$-Laplacian. We verify ball invariance and deduce existence of a weak solution to the full $n \times n$ system via Schauder's fixed-point theorem. Under a sign condition on the incoming weights, the solution can be chosen nonzero.
\end{abstract}



\section{Introduction}

Let $\Omega \subset \R^N$ ($N \geq 1$) be a bounded domain with Lipschitz boundary $\partial\Omega$, and let $n \geq 2$ be an integer. For $i=1,\dots,n$, we study the $n \times n$ Dirichlet system
\begin{equation}\label{eq:1.1}
\begin{cases}
-\mathrm{div}\left(\left|\nabla u_i\right|^{p(x)-2}\nabla u_i\right) = \lambda_i |u_i|^{q_i(x)-2}u_i + \displaystyle\sum_{j \neq i} \alpha_{ij}(x) |u_j|^{r_{ij}(x)-2}u_j & \text{in } \Omega, \\
u_i = 0 & \text{on } \partial\Omega,
\end{cases}
\end{equation}
where $\lambda_i > 0$, $\alpha_{ij} \in L^\infty(\Omega)$ for $i \neq j$, and the variable exponents $p, q_i, r_{ij} \in C(\overline{\Omega})$ satisfy
\[
2 < p^- \leq p(x) \leq p^+ < \infty, \qquad 2 \leq q_i^- \leq q_i(x) \leq q_i^+ < p^-, \quad 1 < r_{ij}^- \leq r_{ij}(x) \leq r_{ij}^+ < p^-
\]
for all $x \in \overline{\Omega}$, $i \in \{1,\dots,n\}$, and $j \neq i$. Here, for any exponent $h \in C(\overline{\Omega})$, we write $h^- := \min_{x \in \overline{\Omega}} h(x)$ and $h^+ := \max_{x \in \overline{\Omega}} h(x)$. Throughout the paper, ``subhomogeneous'' refers to sub-principal growth relative to the $p(x)$-Laplacian ($q_i^+ < p^-$ and $r_{ij}^+ < p^-$), distinct from subquadratic reaction growth ($q_i^+ < 2$). We use the convention $|t|^{s-2}t=0$ at $t=0$ for $s>1$.

\begin{remark}[Linear Coupling Special Case]
When $r_{ij}(x) \equiv 2$ for all $i \neq j$, the coupling term reduces to $\sum_{j \neq i} \alpha_{ij}(x) u_j$, and for $n = 2$ with $\alpha_{12} = \alpha_1$ and $\alpha_{21} = \alpha_2$ it recovers the $2 \times 2$ system with asymmetric weights $\alpha_1, \alpha_2 \in L^\infty(\Omega)$.
\end{remark}

Partial differential equations with non-standard variable growth, most notably those governed by the $p(x)$-Laplacian operator
\[
\Delta_{\px} u := \mathrm{div}\left(|\nabla u|^{p(x)-2}\nabla u\right),
\]
arise in models of electrorheological fluids and image restoration \cite{CLR,Ruz}. Unlike the classical constant exponent $p$-Laplacian, the modular functional
\[
\rho_{\px}(u) := \int_{\Omega} |u(x)|^{p(x)} dx
\]
generally lacks scaling homogeneity when $p$ varies with $x$, requiring careful control between Luxemburg norms and modulars alongside embedding and monotonicity estimates.

When $n \geq 2$ interacting fields or state variables are coupled in a system of $p(x)$-Laplacian equations, existence cannot always be reduced to unconstrained minimization of a single joint scalar functional. In particular, when cross-coupling weights $\alpha_{ij}$ are asymmetric ($\alpha_{ij} \neq \alpha_{ji}$) or nonlinear couplings do not stem from a common potential, the vector residual of the system need not be the G\^ateaux derivative of a single scalar energy on $\big(W_0^{1,\px}(\Omega)\big)^n$.

For an $n$-component system with state $\mathbf{u} = (u_1,\dots,u_n)$ and frozen cross-state $\mathbf{v} = (v_1,\dots,v_n)$, organizing local self-energies on the diagonal $\mathcal{E}_{ii}(u_i)$ and cross-component interaction energies off the diagonal $\mathcal{E}_{ij}(u_i,v_j)$ ($i \neq j$) into an $n \times n$ \emph{energy matrix}
\[
A(\mathbf{u};\mathbf{v}) = \left[\mathcal{E}_{ij}(u_i,v_j)\right]_{1 \leq i,j \leq n}
\]
provides a systematic way to separate intra-component dynamics from inter-component coupling. Summing across the $i$-th row of $A$ with $\mathbf{v}_{-i} := (v_m)_{m \neq i}$ frozen defines a single-variable functional
\[
J_i(w; \mathbf{v}_{-i}):= \sum_{j=1}^n \mathcal{E}_{ij}(w, v_j)
\]
for each component $i \in \{1,\dots,n\}$. Minimizing each row-sum functional on $W_0^{1,\px}(\Omega)$ decouples the $n \times n$ system into $n$ scalar variational subproblems. If a row has several minimizers, this procedure alone gives no preferred choice. For the fixed-point argument we freeze the self-reaction at $v_i$ as well. Assembling the resulting solutions into an operator $\Phi$ on $\left(W_0^{1,\px}(\Omega)\right)^n$ recovers a weak solution of the full system at any fixed point $\mathbf{u}^* = \Phi(\mathbf{u}^*)$.

The analytical theory of variable exponent Lebesgue and Sobolev spaces $L^{\px}(\Omega)$ and $W^{1,\px}(\Omega)$ underpins non-standard growth partial differential equations arising in electrorheological fluids, nonlinear elasticity, and image processing \cite{cruz2013variable,CLR,DHHR,FZ01,Ruz}. Foundational existence and multiplicity results for scalar $p(x)$-Laplacian Dirichlet problems were established by Fan and Zhang \cite{FanZhang2003} and extended to broader boundary conditions and geometric settings by subsequent authors, including Deng \cite{Deng2009} for Robin problems, Benslimane et al. \cite{Benslimane2021} for complete manifolds, and Jourhmane, El Mfadel, and Kassidi \cite{Jourhmane2026} for periodic problems.

For coupled elliptic systems involving variable exponents, such as $(p(x),q(x))$-Laplacian, convective, or non-variational systems, existing literature frequently relies on two methods.
\begin{itemize}
\item \textit{Direct variational and critical-point methods on product spaces.} When the coupled system possesses a global potential functional on $\prod_{i=1}^n W_0^{1,p_i(\cdot)}(\Omega)$, solutions are sought via direct minimization, mountain pass arguments, or linking or fountain-type theorems. El Hamidi \cite{EH} studied elliptic systems with nonstandard growth. In the whole-space problem of Ogras, Mashiyev, Avci, and Yucedag \cite{OMAY}, the two reactions are partial derivatives of the same potential. In \eqref{eq:1.1}, even linear cross-terms with $\alpha_{12}\ne\alpha_{21}$ may prevent such a representation.
\item \textit{Sub- and supersolutions, fixed points, and topological degree.} For non-variational, gradient-dependent, or singular coupled systems where a single unconstrained potential is unavailable, existence and multiplicity are frequently studied via sub- and supersolution arguments combined with topological degree and fixed-point theorems. Nabab and V\'elin \cite{NababVelin2021} use degree theory for a system with gradient dependence. Moussaoui, Nabab, and V\'elin \cite{MoussaouiNababVelin2024} combine sub- and supersolutions with Schauder's theorem for singular convective systems. In \eqref{eq:1.1} compactness in $L^{r_{ij}(\cdot)}(\Omega)$ suffices for each cross-term.
\end{itemize}

Zhang \cite{Zh} considered two equations with cross-reactions of the form $\lambda f(x,v)$ and $\lambda g(x,u)$. Ala, Afrouzi, Zhang, and Niknam \cite{AAZN} treated systems containing both self- and cross-reactions. In \eqref{eq:1.1}, the power $r_{ij}(x)$ and weight $\alpha_{ij}(x)$ may be specified separately for each ordered pair of components.

Compared with standard approaches in the variable exponent PDE literature, three aspects of the present paper deserve emphasis.
\begin{itemize}
\item When the system has no single joint scalar functional, we can still organize self-energies and asymmetric cross-component couplings into an $n \times n$ energy matrix $A(\mathbf{u};\mathbf{v}) = [\mathcal{E}_{ij}(u_i,v_j)]$ and form row-sum functionals $J_i(\cdot;\mathbf{v}_{-i})$ by freezing cross-states. This explicitly separates local energy terms from coupling terms and handles general asymmetric coupling weights $\alpha_{ij} \in L^\infty(\Omega)$ without requiring symmetry of the interaction potential.
\item We solve each of the $n$ row-wise minimization problems via the direct method in $W_0^{1,\px}(\Omega)$. We then freeze the self-reaction as well and pass to a fixed point of $\Phi(\mathbf{v})=\left(\widehat S_1(\mathbf v),\dots,\widehat S_n(\mathbf v)\right)$ on a closed ball $B_R\subset\left(W_0^{1,\px}(\Omega)\right)^n$ using modular--norm bounds. For the original row minimizers we obtain strong subsequential convergence via the $(S_+)$ property of the $p(x)$-Laplacian.
\item In the regime $2< p^- \leq p(x) \leq p^+ < \infty$ with $2 \leq q_i^- \leq q_i(x) \leq q_i^+ < p^-$ and $1 < r_{ij}^- \leq r_{ij}(x) \leq r_{ij}^+ < p^-$, we make explicit how subhomogeneous exponents give coercivity and ball invariance for large $R$, while the distance between critical points on bounded sets is controlled by small $\lambda_i > 0$ via the superquadratic monotonicity bound of the $p(x)$-Laplacian.
\end{itemize}

\section{Functional Framework and Preliminary Background}

We recall standard facts from variable exponent space theory. For more details, and the proof of the following propositions, we refer the reader to \cite{cruz2013variable,FZ01,DHHR}.

Let $\Omega \subset \R^N$ be a bounded Lipschitz domain and let $p \in C(\overline{\Omega})$ satisfy $2 < p^- \leq p(x) \leq p^+ < \infty$. The \emph{variable exponent Lebesgue space} $L^{\px}(\Omega)$ is defined by
\[
L^{\px}(\Omega):= \left\{ u : \Omega \to \R \text{ measurable} : \rho_{\px}(u) := \int_{\Omega} |u(x)|^{p(x)} dx < \infty \right\},
\]
endowed with the \emph{Luxemburg norm}
\[
\norm{u}_{\px}:= \inf\left\{ \mu > 0 : \rho_{\px}\!\left(\frac{u}{\mu}\right) \leq 1 \right\}.
\]

The \emph{variable exponent Sobolev space} $W^{1,\px}(\Omega)$ is defined by
\[
W^{1,\px}(\Omega) := \left\{ u \in L^{\px}(\Omega) : |\nabla u| \in L^{\px}(\Omega) \right\},
\]
with norm $\norm{u}_{1,\px} := \norm{u}_{\px} + \norm{\nabla u}_{\px}$, where $\norm{\nabla u}_{\px} := \norm{|\nabla u|}_{\px}$. We denote by $W_0^{1,\px}(\Omega)$ the closure of $C_0^\infty(\Omega)$ in $W^{1,\px}(\Omega)$ with respect to the norm $\norm{\cdot}_{1,\px}$.

\subsection{Fundamental Properties and Inequalities}\label{sec:3.2}

\begin{itemize}
\item  Since $2 < p^- \leq p^+ < \infty$, the spaces $L^{\px}(\Omega)$, $W^{1,\px}(\Omega)$, and $W_0^{1,\px}(\Omega)$ are separable and reflexive Banach spaces. The conjugate exponent $p'(x) := \frac{p(x)}{p(x)-1}$ satisfies $1 < (p')^- \leq p'(x) \leq (p')^+ < \infty$, and $(L^{\px}(\Omega))^* \cong L^{p'(\cdot)}(\Omega)$.
\item For all $u \in L^{\px}(\Omega)$ and $v \in L^{p'(\cdot)}(\Omega)$,
\begin{align}
\int_{\Omega} |u(x)v(x)| dx \leq \left(\frac{1}{p^-} + \frac{1}{(p')^-}\right) \norm{u}_{\px}\norm{v}_{p'(\cdot)} \leq 2\norm{u}_{\px}\norm{v}_{p'(\cdot)}.
\end{align}
\item For any $u \in L^{\px}(\Omega)$,
\begin{align}
\norm{u}_{\px} \geq 1 &\implies \norm{u}_{\px}^{p^-} \leq \rho_{\px}(u) \leq \norm{u}_{\px}^{p^+}, \label{eq:3.1}\\
\norm{u}_{\px} \leq 1 &\implies \norm{u}_{\px}^{p^+} \leq \rho_{\px}(u) \leq \norm{u}_{\px}^{p^-}. \label{eq:3.2}
\end{align}
Consequently, for all $u \in L^{\px}(\Omega)$,
\begin{equation}\label{eq:3.3}
\min\left\{\norm{u}_{\px}^{p^-},\norm{u}_{\px}^{p^+}\right\}\leq \rho_{\px}(u) \leq \max\left\{\norm{u}_{\px}^{p^-},\norm{u}_{\px}^{p^+}\right\}.
\end{equation}
\item For continuous $p$ on $\overline{\Omega}$ with $2 < p^- \leq p^+ < \infty$, there exists a constant $C_p = C_p(p,\Omega) > 0$ such that
\begin{equation}\label{eq:3.3a}
\norm{u}_{\px} \leq C_p \norm{\nabla u}_{\px} \quad \text{for all } u \in W_0^{1,\px}(\Omega).
\end{equation}
Hence the gradient norm is an equivalent norm. Throughout the remainder of the paper, we set 
\[
\norm{u}_{W_0} := \norm{\nabla u}_{\px} \quad \text{for all } u \in W_0^{1,\px}(\Omega).
\]
\item For continuous subcritical exponents $1 \leq s(x)<p^*(x)$ on $\overline{\Omega}$, where $p^*(x)=\frac{Np(x)}{N-p(x)}$ if $p(x)<N$ and $p^*(x)=\infty$ if
    $p(x)\geq N$, we have the compact embedding $W_0^{1,\px}(\Omega) \hookrightarrow\hookrightarrow L^{s(\cdot)}(\Omega)$ \cite{FZ01}. In this paper we only need $1<s^-\leq s^+\leq p^-$, for which the relevant embeddings are
\[
W_0^{1,\px}(\Omega) \hookrightarrow W_0^{1,p^-}(\Omega) \hookrightarrow\hookrightarrow L^{p^-}(\Omega) \hookrightarrow L^{s(\cdot)}(\Omega),
\]
where "$ \hookrightarrow $" implies the continuous embedding. In particular, since $q_i^+ < p^-$, $r_{ij}^+ < p^-$, and $p^- > 2$, we have $W_0^{1,\px}(\Omega) \hookrightarrow\hookrightarrow L^{q_i(\cdot)}(\Omega)$, $W_0^{1,\px}(\Omega) \hookrightarrow\hookrightarrow L^{r_{ij}(\cdot)}(\Omega)$, $W_0^{1,\px}(\Omega) \hookrightarrow\hookrightarrow L^2(\Omega)$, and $W_0^{1,\px}(\Omega) \hookrightarrow\hookrightarrow L^{p'(\cdot)}(\Omega)$.
\item For $s\in C(\overline{\Omega})$ with $1<s^-\leq s^+<\infty$, the map $v\mapsto |v|^{s(\cdot)-2}v$ is continuous from $L^{s(\cdot)}(\Omega)$ to $L^{s'(\cdot)}(\Omega)$ \cite{FZ01}. We use the standard bound
\[
\norm{|v|^{s(\cdot)-2}v}_{s'(\cdot)}\leq \max\bigl\{\norm{v}_{s(\cdot)}^{s^--1},\norm{v}_{s(\cdot)}^{s^+-1}\bigr\}.
\]
\end{itemize}

Define the operator $\mathcal{A}: W_0^{1,\px}(\Omega) \to \left(W_0^{1,\px}(\Omega)\right)^*$ by
\[
\langle \mathcal{A}(u), v\rangle:= \int_{\Omega} |\nabla u(x)|^{p(x)-2} \nabla u(x) \cdot \nabla v(x) dx, \quad u,v \in W_0^{1,\px}(\Omega),
\]
where $\langle\cdot, \cdot\rangle$ denotes the duality pairing between $\left(W_0^{1,\px}(\Omega)\right)^*$ and $W_0^{1,\px}(\Omega)$.

We use the following standard properties of $\mathcal{A}$ \cite{FanZhang2003}.
\begin{itemize}
\item $\mathcal{A}$ is a strictly monotone homeomorphism onto the dual of $W_0^{1,\px}(\Omega)$ and maps bounded sets to bounded sets.
\item $\mathcal{A}$ satisfies the \emph{$(S_+)$ property}. Whenever $u_k \rightharpoonup u$ weakly in $W_0^{1,\px}(\Omega)$ and
\[
\limsup_{k \to \infty} \langle\mathcal{A}(u_k) - \mathcal{A}(u), u_k-u \rangle \leq 0,
\]
it follows that $u_k \to u$ strongly in $W_0^{1,\px}(\Omega)$.
\item \textit{Superquadratic monotonicity estimate ($p^- > 2$).} The standard vector inequality of Lindqvist \cite{Lindqvist}
\[
\left(|\xi|^{r-2}\xi -|\eta|^{r-2}\eta\right) \cdot (\xi - \eta) \geq 2^{2-r} |\xi-\eta|^r \quad \forall \xi,\eta \in \R^N,\quad r \geq 2,
\]
applied pointwise with $r=p(x)\geq p^->2$ and integrated over $\Omega$ gives, for all $u,\tilde{u}\in W_0^{1,\px}(\Omega)$,
\begin{equation}\label{eq:3.4}
\begin{aligned}
\langle\mathcal{A}(u)-\mathcal{A}(\tilde{u}), u-\tilde{u} \rangle & \geq 2^{2-p^+}\rho_{\px}\left(\nabla(u-\tilde{u})\right)\\
&\geq 2^{2-p^+}\min\bigl\{\norm{u-\tilde{u}}_{W_0}^{p^-},\norm{u-\tilde{u}}_{W_0}^{p^+}\bigr\}.
\end{aligned}
\end{equation}
\end{itemize}

\subsection{The Product Space, \texorpdfstring{$n \times n$}{n by n} Energy Matrix, and Row-Sum Functionals}

Set
\[
X_n := \left(W_0^{1,\px}(\Omega)\right)^n, \quad \norm{\mathbf{u}}_{X_n}:= \sum_{i=1}^n \norm{u_i}_{W_0} \quad \text{for }\mathbf{u} = (u_1,\dots,u_n) \in X_n.
\]
Because $W_0^{1,\px}(\Omega)$ is a separable reflexive Banach space and $n \geq 2$ is finite, $(X_n, \norm{\cdot}_{X_n})$ is also a separable reflexive Banach space. For each $i \in \{1,\dots,n\}$ and any $\mathbf{v} = (v_1,\dots,v_n) \in X_n$, we write $\mathbf{v}_{-i} := (v_j)_{j \neq i} \in \big(W_0^{1,\px}(\Omega)\big)^{n-1}$, and for any $R > 0$ we set
\[
B_R:= \left\{ \mathbf{v} \in X_n: \norm{\mathbf{v}}_{X_n} \leq R \right\}, \quad B_R^{W_0} := \left\{ w \in W_0^{1,\px}(\Omega): \norm{w}_{W_0} \leq R \right\}.
\]
For a candidate vector $\mathbf{u} = (u_1,\dots,u_n) \in X_n$ and a frozen vector $\mathbf{v}= (v_1,\dots,v_n) \in X_n$, define the $n \times n$ \emph{energy matrix} $A(\mathbf{u};\mathbf{v}) = [\mathcal{E}_{ij}(u_i,v_j)]_{1 \leq i,j \leq n}$ as follows. On the diagonal we write $\mathcal E_{ii}(u_i,v_i)=\mathcal E_{ii}(u_i)$, with no dependence on $v_i$.
\begin{align}
\mathcal{E}_{ii}(u_i) & := \int_{\Omega} \frac{|\nabla u_i(x)|^{p(x)}}{p(x)} dx - \lambda_i \int_{\Omega} \frac{|u_i(x)|^{q_i(x)}}{q_i(x)} dx, \quad i = 1,\dots,n, \label{eq:3.5}\\
\mathcal{E}_{ij}(u_i, v_j) & := -\int_{\Omega} \alpha_{ij}(x) |v_j(x)|^{r_{ij}(x)-2} v_j(x) u_i(x) dx, \quad 1 \leq i,j \leq n,\quad j \neq i. \label{eq:3.6}
\end{align}
Thus,
\begin{equation}\label{eq:3.4aa}
A(\mathbf{u};\mathbf{v}) =
\begin{bmatrix}
\mathcal{E}_{11}(u_1) & \mathcal{E}_{12}(u_1,v_2) & \cdots & \mathcal{E}_{1n}(u_1,v_n) \\
\mathcal{E}_{21}(u_2,v_1) & \mathcal{E}_{22}(u_2) & \cdots & \mathcal{E}_{2n}(u_2,v_n) \\
\vdots & \vdots & \ddots & \vdots \\
\mathcal{E}_{n1}(u_n,v_1) & \mathcal{E}_{n2}(u_n,v_2) & \cdots & \mathcal{E}_{nn}(u_n)
\end{bmatrix}.
\end{equation}
Summing across the $i$-th row of $A(\cdot;\mathbf{v})$ with $\mathbf{v}_{-i}$ frozen yields the \emph{row-sum functional} $J_i(\cdot; \mathbf{v}_{-i}) : W_0^{1,\px}(\Omega) \to \R$ defined by
\begin{equation}\label{eq:3.7}
J_i(w; \mathbf{v}_{-i}):= \sum_{j=1}^n \mathcal{E}_{ij}(w, v_j) =\int_{\Omega} \frac{|\nabla w|^{p(x)}}{p(x)} dx -\lambda_i \int_{\Omega} \frac{|w|^{q_i(x)}}{q_i(x)}dx
-\sum_{j \neq i} \int_{\Omega} \alpha_{ij}(x) |v_j|^{r_{ij}(x)-2}v_j w dx.
\end{equation}

\begin{definition}
A tuple $\mathbf{u} = (u_1,\dots,u_n) \in X_n$ is a \emph{weak solution} of the $n \times n$ system \eqref{eq:1.1} if for every $i \in \{1,\dots,n\}$ and every $\varphi_i \in W_0^{1,\px}(\Omega)$,
\begin{equation}\label{eq:3.7a}
\langle\mathcal{A}(u_i)\rangle{\varphi_i}= \lambda_i \int_{\Omega} |u_i|^{q_i(x)-2}u_i \varphi_i dx + \sum_{j \neq i} \int_{\Omega} \alpha_{ij}(x) |u_j|^{r_{ij}(x)-2}u_j \varphi_i dx.
\end{equation}
\end{definition}

\section{Main Results}

We first state our hypotheses.

\begin{assumption}\label{ass:4.1}
Suppose that $n\geq 2$ and the following conditions hold.
\begin{enumerate}
\item [(i)] $\Omega \subset \R^N$ ($N \geq 1$) is a bounded Lipschitz domain.
\item [(ii)] $p, q_i, r_{ij} \in C(\overline{\Omega})$ satisfy
\[
2 < p^-\leq p(x) \leq p^+ < \infty, \quad 2 \leq q_i^- \leq q_i(x) \leq q_i^+ < p^-, \quad 1 < r_{ij}^- \leq r_{ij}(x) \leq r_{ij}^+ < p^-
\]
for all $x \in \overline{\Omega}$, $i \in \{1,\dots,n\}$, and $j \neq i$.
\item [(iii)] $\lambda_i > 0$ for $i = 1,\dots,n$, and $\alpha_{ij} \in L^\infty(\Omega)$ for all $1 \leq i,j \leq n$ with $j \neq i$.
\end{enumerate}
\end{assumption}

\begin{lemma}\label{lem:4.2}
Under Assumption \ref{ass:4.1}, fix $i \in \{1,\dots,n\}$ and let $\mathbf{v}_{-i} = (v_j)_{j \neq i}$ with $v_j \in W_0^{1,\px}(\Omega)$. Then the row-sum functional $J_i(\cdot; \mathbf{v}_{-i})$ defined in \eqref{eq:3.7} is G\^ateaux differentiable, coercive, and sequentially weakly lower semicontinuous on $W_0^{1,\px}(\Omega)$. Consequently, the set of global minimizers
\begin{equation}\label{eq:4.1a}
\mathcal{S}_i(\mathbf{v}_{-i}):= \left\{ u \in W_0^{1,\px}(\Omega) : J_i(u; \mathbf{v}_{-i}) = \inf_{w \in W_0^{1,\px}(\Omega)} J_i(w; \mathbf{v}_{-i}) \right\}
\end{equation}
is nonempty, and every $u_i \in \mathcal{S}_i(\mathbf{v}_{-i})$ satisfies the weak equation
\begin{equation}\label{eq:4.1}
\begin{aligned}
\langle\mathcal{A}(u_i),\varphi\rangle &= \lambda_i \int_{\Omega} |u_i|^{q_i(x)-2}u_i \varphi dx
+ \sum_{j \neq i} \int_{\Omega} \alpha_{ij}(x) |v_j|^{r_{ij}(x)-2}v_j \varphi dx,\, \forall \varphi \in W_0^{1,\px}(\Omega).
\end{aligned}
\end{equation}
Moreover, there exist constants $C_{2,i} > 0$ and $C_{3,ij} > 0$ (depending only on $p^\pm, q_i^\pm, r_{ij}^\pm, \Omega$ and the embedding constants) such that for any minimizer $u_i \in \mathcal{S}_i(\mathbf{v}_{-i})$ with $\norm{u_i}_{W_0} \geq 1$,
\begin{equation}\label{eq:4.2}
\begin{aligned}
\norm{u_i}_{W_0}^{p^- - 1} &\leq C_{2,i} q_i^- \lambda_i \left( \norm{u_i}_{W_0}^{q_i^+ - 1} + \norm{u_i}_{W_0}^{q_i^- - 1} \right) + \sum_{j \neq i} C_{3,ij} \norm{\alpha_{ij}}_{L^\infty}
\left( \norm{v_j}_{W_0}^{r_{ij}^+ - 1} + \norm{v_j}_{W_0}^{r_{ij}^- - 1} \right).
\end{aligned}
\end{equation}
\end{lemma}

\begin{proof}
Fix $i \in \{1,\dots,n\}$ and $\mathbf{v}_{-i} = (v_j)_{j \neq i}$ in $\big(W_0^{1,\px}(\Omega)\big)^{n-1}$. Because $p^- > 2$ and $q_i^- \geq 2$, the integrands $\frac{1}{p(x)}|\xi|^{p(x)}$ (for $\xi \in \R^N$) and $\frac{1}{q_i(x)} |s|^{q_i(x)}$ (for $s \in \R$) are $C^1$ with derivatives $|\xi|^{p(x)-2}\xi$ and $|s|^{q_i(x)-2}s$, respectively. Thus the standard differentiability theorem for the corresponding integral functionals applies \cite{FZ01}. Since $r_{ij}^+ < p^-$ and $r_{ij}^- > 1$, for each $j \neq i$ the embedding $W_0^{1,\px}(\Omega) \hookrightarrow L^{r_{ij}(\cdot)}(\Omega)$ gives $|v_j|^{r_{ij}(\cdot)-2}v_j \in L^{r_{ij}'(\cdot)}(\Omega)$. By the compact embedding $W_0^{1,\px}(\Omega) \hookrightarrow\hookrightarrow L^{r_{ij}(\cdot)}(\Omega)$ (and duality), each cross-coupling functional
\begin{equation*}
w \mapsto -\int_{\Omega} \alpha_{ij}(x) |v_j|^{r_{ij}(x)-2}v_j w dx
\end{equation*}
is continuous and linear (hence G\^ateaux differentiable) on $W_0^{1,\px}(\Omega)$. Thus $J_i(\cdot; \mathbf{v}_{-i})$ is G\^ateaux differentiable on $W_0^{1,\px}(\Omega)$ with the derivative
\begin{align}
\langle J_i'(w; \mathbf{v}_{-i})\rangle{\varphi} &= \langle \mathcal{A}(w)\rangle{\varphi} - \lambda_i \int_{\Omega} |w|^{q_i(x)-2}w \varphi dx-\sum_{j \neq i} \int_{\Omega} \alpha_{ij}(x) |v_j|^{r_{ij}(x)-2}v_j \varphi dx
\end{align}
for all $w, \varphi \in W_0^{1,\px}(\Omega)$. Let $w_k \rightharpoonup w$ in $W_0^{1,\px}(\Omega)$ and consider the terms of $J_i(w; \mathbf{v}_{-i})$ in \eqref{eq:3.7}. The modular gradient functional $w \mapsto \int_{\Omega} \frac{|\nabla w|^{p(x)}}{p(x)} dx$ is convex and continuous on $W_0^{1,\px}(\Omega)$, hence weakly lower semicontinuous. As well, since $q_i^+ < p^-$, we have $W_0^{1,\px}(\Omega) \hookrightarrow\hookrightarrow L^{q_i(\cdot)}(\Omega)$. Thus $w_k \rightharpoonup w$ in $W_0^{1,\px}(\Omega)$ implies $w_k \to w$ strongly in $L^{q_i(\cdot)}(\Omega)$, so it follows
\begin{equation*}
\int_{\Omega} \frac{|w_k|^{q_i(x)}}{q_i(x)} dx \to \int_{\Omega} \frac{|w|^{q_i(x)}}{q_i(x)} dx.
\end{equation*}
For each $j \neq i$, since $r_{ij}^+ < p^-$, we have $W_0^{1,\px}(\Omega) \hookrightarrow\hookrightarrow L^{r_{ij}(\cdot)}(\Omega)$, and since $r_{ij}(x) > 1$ is bounded away from $1$, $r_{ij}'(\cdot)$ is bounded. Thus because $|v_j|^{r_{ij}(\cdot)-2}v_j \in L^{r_{ij}'(\cdot)}(\Omega)$ and $\alpha_{ij} \in L^\infty(\Omega)$, H\"older's inequality and $w_k \to w$ in $L^{r_{ij}(\cdot)}(\Omega)$ yield
\begin{align*}
&\left|\int_{\Omega} \alpha_{ij}(x) |v_j|^{r_{ij}(x)-2}v_j (w_k - w) dx \right|\\
&\quad \leq 2 \norm{\alpha_{ij}}_{L^\infty} \norm{|v_j|^{r_{ij}(\cdot)-2}v_j}_{r_{ij}'(\cdot)} \norm{w_k - w}_{r_{ij}(\cdot)} \longrightarrow 0.
\end{align*}
Hence $J_i(\cdot; \mathbf{v}_{-i})$ is sequentially weakly lower semicontinuous on $W_0^{1,\px}(\Omega)$.

Now suppose $\norm{w}_{W_0} > 1$. By \eqref{eq:3.1} and $p(x) \leq p^+$,
\begin{equation*}
\int_{\Omega} \frac{|\nabla w|^{p(x)}}{p(x)} dx \geq \frac{1}{p^+} \rho_{\px}(\nabla w) \geq \frac{1}{p^+} \norm{w}_{W_0}^{p^-}.
\end{equation*}
For the self-reaction term, applying \eqref{eq:3.3} in $L^{q_i(\cdot)}(\Omega)$ and the continuous embedding $W_0^{1,\px}(\Omega) \hookrightarrow L^{q_i(\cdot)}(\Omega)$ provides $\norm{w}_{q_i(\cdot)} \leq C_{1,i}\norm{w}_{W_0}$ which yields

\begin{align*}
\lambda_i \int_{\Omega} \frac{|w|^{q_i(x)}}{q_i(x)}dx\leq \frac{\lambda_i}{q_i^-} \rho_{q_i(\cdot)}(w)\leq \frac{\lambda_i}{q_i^-} \left(\norm{w}_{q_i(\cdot)}^{q_i^+} + \norm{w}_{q_i(\cdot)}^{q_i^-}\right)\leq C_{2,i} \lambda_i \left(\norm{w}_{W_0}^{q_i^+} + \norm{w}_{W_0}^{q_i^-}\right).
\end{align*}
For each cross-coupling term ($j \neq i$), using H\"older's inequality in $L^{r_{ij}(\cdot)}(\Omega) \times L^{r_{ij}'(\cdot)}(\Omega)$, the power estimate in Section \ref{sec:3.2} in $L^{r_{ij}(\cdot)}(\Omega)$ applied to $v_j$, and the related continuous embeddings, which provide $\norm{w}_{r_{ij}(\cdot)} \leq \tilde{c}_{ij}\norm{w}_{W_0}$ and $\norm{v_j}_{r_{ij}(\cdot)} \leq \tilde{c}_{ij}\norm{v_j}_{W_0}$, we have
\begin{align*}
\left|\int_{\Omega} \alpha_{ij}(x) |v_j|^{r_{ij}(x)-2}v_j w dx\right|
&\leq 2 \norm{\alpha_{ij}}_{L^\infty} \norm{|v_j|^{r_{ij}(\cdot)-2}v_j}_{r_{ij}'(\cdot)} \norm{w}_{r_{ij}(\cdot)} \\
&\leq C_{3,ij} \norm{\alpha_{ij}}_{L^\infty} \left(\norm{v_j}_{W_0}^{r_{ij}^+ - 1} + \norm{v_j}_{W_0}^{r_{ij}^- - 1}\right) \norm{w}_{W_0}.
\end{align*}
We will use the following constants in both estimates and in the fixed-point argument below.
\begin{equation}\label{eq:4.2aa}
C_{2,i}=\frac{2}{q_i^-}\max\{C_{1,i}^{q_i^-},C_{1,i}^{q_i^+}\},\quad
C_{3,ij}=2\max\{\tilde c_{ij}^{r_{ij}^-},\tilde c_{ij}^{r_{ij}^+}\}.
\end{equation}
Then for $\norm{w}_{W_0} > 1$, it reads
\begin{align*}
J_i(w; \mathbf{v}_{-i}) &\geq \frac{1}{p^+} \norm{w}_{W_0}^{p^-} - C_{2,i}\lambda_i\left(\norm{w}_{W_0}^{q_i^+} + \norm{w}_{W_0}^{q_i^-}\right)\\
&\quad - \sum_{j \neq i} C_{3,ij}\norm{\alpha_{ij}}_{L^\infty} \left(\norm{v_j}_{W_0}^{r_{ij}^+ - 1} + \norm{v_j}_{W_0}^{r_{ij}^- - 1}\right)\norm{w}_{W_0}.
\end{align*}
Because $2 \leq q_i^- \leq q_i^+ < p^-$, the leading power $\norm{w}_{W_0}^{p^-}$ dominates as $\norm{w}_{W_0} \to +\infty$, so $J_i(w; \mathbf{v}_{-i}) \to +\infty$. On the other hand, by reflexivity of $W_0^{1,\px}(\Omega)$ together with coercivity and sequential weak lower semicontinuity of $J_i(\cdot; \mathbf{v}_{-i})$, the direct method (of the calculus of variations) shows that $\mathcal{S}_i(\mathbf{v}_{-i})$ is nonempty. Furthermore, every $u_i \in \mathcal{S}_i(\mathbf{v}_{-i})$ satisfies $J_i'(u_i; \mathbf{v}_{-i}) = 0$ in $\left(W_0^{1,\px}(\Omega)\right)^*$, which is \eqref{eq:4.1}.

Lastly, we obtain  a priori estimate. In doing so, by testing \eqref{eq:4.1} with $\varphi = u_i$ gives
\begin{equation*}
\rho_{\px}(\nabla u_i) = \langle \mathcal{A}(u_i), u_i\rangle = \lambda_i \rho_{q_i(\cdot)}(u_i) + \sum_{j \neq i} \int_{\Omega} \alpha_{ij}(x) |v_j|^{r_{ij}(x)-2}v_j u_i dx.
\end{equation*}
For $\norm{u_i}_{W_0} \geq 1$, applying \eqref{eq:3.1} on the left and the upper bounds (obtained above) on the right gives
\begin{align*}
\norm{u_i}_{W_0}^{p^-} &\leq C_{2,i} q_i^- \lambda_i \left(\norm{u_i}_{W_0}^{q_i^+} + \norm{u_i}_{W_0}^{q_i^-}\right) +\sum_{j \neq i} C_{3,ij} \norm{\alpha_{ij}}_{L^\infty} \left(\norm{v_j}_{W_0}^{r_{ij}^+ - 1} + \norm{v_j}_{W_0}^{r_{ij}^- - 1}\right)\norm{u_i}_{W_0}.
\end{align*}
Dividing through by $\norm{u_i}_{W_0} \geq 1$ yields \eqref{eq:4.2}. This completes the proof.
\end{proof}

\begin{lemma}\label{lem:4.3}
Under Assumption \ref{ass:4.1}, fix $i \in \{1,\dots,n\}$ and let $M > 0$ and $\eta \in (0, 1]$ be given. There exists a threshold $\lambda_i^* = \lambda_i^*(M, \eta, p, q_i, \Omega) > 0$ such that whenever $0 < \lambda_i < \lambda_i^*$ and $\norm{v_j}_{W_0} \leq M$ for all $j \neq i$, there cannot exist two distinct critical points $u_i, \tilde{u}_i \in B_M^{W_0}$ of $J_i(\cdot; \mathbf{v}_{-i})$ with $\norm{u_i - \tilde{u}_i}_{W_0} \geq \eta$. In particular, if all global minimizers in $\mathcal{S}_i(\mathbf{v}_{-i})$ lie in $B_M^{W_0}$ and are separated by at least $\eta$ whenever distinct, then $\mathcal{S}_i(\mathbf{v}_{-i})$ is a singleton.
\end{lemma}

\begin{proof}
Let $u_i, \tilde{u}_i \in B_M^{W_0}$ be two critical points of $J_i(\cdot; \mathbf{v}_{-i})$ with $\norm{u_i - \tilde{u}_i}_{W_0} \geq \eta$. Subtracting \eqref{eq:4.1} obtained for $\tilde{u}_i$ from that obtained for $u_i$ and choosing $\varphi = u_i - \tilde{u}_i$ gives
\begin{equation}\label{eq:4.3}
\begin{aligned}
\langle \mathcal{A}(u_i) - \mathcal{A}(\tilde{u}_i), u_i - \tilde{u}_i\rangle = \lambda_i \int_{\Omega} \left(|u_i|^{q_i(x)-2}u_i -|\tilde{u}_i|^{q_i(x)-2}\tilde{u}_i\right)(u_i -\tilde{u}_i) dx.
\end{aligned}
\end{equation}
The same sum 
\[
\sum_{j \neq i} \int_{\Omega} \alpha_{ij}(x) |v_j|^{r_{ij}(x)-2}v_j (u_i - \tilde{u}_i)dx
\]
occurs in both equations and cancels identically, because the frozen cross-state is the same.
Setting $z := u_i - \tilde{u}_i$, on the left-hand side of \eqref{eq:4.3} inequality \eqref{eq:3.4} gives
\begin{equation*}
\langle\mathcal{A}(u_i) - \mathcal{A}(\tilde{u}_i), u_i-\tilde{u}_i\rangle \geq 2^{2 - p^+} \min\left\{\norm{z}_{W_0}^{p^-}, \norm{z}_{W_0}^{p^+}\right\}.
\end{equation*}
Since $p^+ \geq p^- > 2$, for any $\norm{z}_{W_0} \geq \eta$ with $\eta \in (0, 1]$ we have
\[
\min\{\norm{z}_{W_0}^{p^-}, \norm{z}_{W_0}^{p^+}\} \geq \eta^{p^+},
\]
while
\[
\norm{z}_{W_0} \leq \norm{u_i}_{W_0} + \norm{\tilde{u}_i}_{W_0} \leq 2M
\]
implies
\[
\norm{z}_{W_0}^2 \leq 4M^2.
\]
Hence
\begin{equation}\label{eq:4.4}
\langle \mathcal{A}(u_i) - \mathcal{A}(\tilde{u}_i), u_i-\tilde{u}_i\rangle \geq \frac{2^{2 - p^+} \eta^{p^+}}{4M^2} \norm{z}_{W_0}^2 =: \kappa_{2,i}(M, \eta, p^+) \norm{z}_{W_0}^2.
\end{equation}
On the right-hand side of \eqref{eq:4.3}, since $q_i(x) \geq q_i^- \geq 2$ on $\overline{\Omega}$, the function $s \mapsto |s|^{q_i(x)-2}s$ is locally Lipschitz on bounded intervals. Because $\norm{u_i}_{W_0}, \norm{\tilde{u}_i}_{W_0}\leq M$ and $W_0^{1,\px}(\Omega)\hookrightarrow L^{q_i(\cdot)}(\Omega)\hookrightarrow L^2(\Omega)$, both critical points are bounded in $L^2(\Omega)$. To estimate the integral, we also use the embedding $W_0^{1,\px}(\Omega)\hookrightarrow L^{q_i^+}(\Omega)$. Put $b=q_i^+$, $H = |u_i|+ |\tilde u_i|$, and $f_x(s)=|s|^{q_i(x)-2}s$. If $b>2$, the mean value theorem gives
\[
0\leq \left(f_x(u_i)-f_x(\tilde u_i)\right)z \leq (b-1)\left(1+H^{b-2}\right)|z|^2.
\]
Indeed, between $u_i(x)$ and $\tilde u_i(x)$ the derivative is bounded by $b-1$ for $|s|\leq 1$ and by $(b-1)H^{b-2}$ for $|s|>1$. H\"older's inequality with exponents $b/(b-2)$ and $b/2$ then gives
\[
\int_\Omega H^{b-2}|z|^2 dx\leq \left(\norm{u_i}_b+\norm{\tilde u_i}_b \right)^{b-2}\norm{z}_b^2.
\]
For $s=2,b$, let
\[
\norm{w}_s\leq D_s\norm{w}_{W_0}.
\]
Since $b<p^-$ and both critical points lie in $B_M^{W_0}$, we obtain
\begin{align*}
\lambda_i \int_{\Omega} \left(|u_i|^{q_i(x)-2}u_i-|\tilde{u}_i|^{q_i(x)-2}\tilde{u}_i\right)(u_i - \tilde{u}_i) dx &\leq \lambda_i(b-1)\left(\norm{z}_2^2+(2D_b M)^{b-2}\norm{z}_b^2\right)\\
&\leq \lambda_i C_{5,i} \norm{z}_{W_0}^2,
\end{align*}
where $C_{5,i}=(b-1)\left(D_2^2+(2D_b M)^{b-2}D_b^2\right)$. When $b=2$, $q_i(x)=2$ everywhere and the integral is exactly $\norm{z}_2^2$, so we take $C_{5,i}=D_2^2$.
Combining this with \eqref{eq:4.3} and \eqref{eq:4.4} yields
\begin{equation*}
\left(\kappa_{2,i} - \lambda_i C_{5,i}\right) \norm{z}_{W_0}^2 \leq 0.
\end{equation*}
Setting $\lambda_i^*:= \frac{\kappa_{2,i}}{C_{5,i}} > 0$, whenever $0 < \lambda_i < \lambda_i^*$ we get $\norm{z}_{W_0} = 0$, contradicting $\norm{z}_{W_0} \geq \eta > 0$. Thus as all minimizers are critical points, the stated separation assumption implies uniqueness in that case.
\end{proof}

\begin{remark}\label{rem:4.4}
Under Assumption \ref{ass:4.1}, suppose $u_i, \tilde{u}_i \in B_\delta^{W_0}$ are two critical points of $J_i(\cdot;\mathbf{v}_{-i})$ with $\delta \in (0, 1/2]$, and set $z := u_i - \tilde{u}_i$, so $\norm{z}_{W_0} \leq 2\delta \leq 1$. Repeating the difference argument with \eqref{eq:3.4} and the integral estimate for $s \mapsto |s|^{q_i(x)-2}s$ via $W_0^{1,\px}(\Omega)\hookrightarrow L^{q_i^+}(\Omega)\hookrightarrow L^2(\Omega)$ in Lemma \ref{lem:4.3} with $M=\delta$ yields
\[
2^{2-p^+} \norm{z}_{W_0}^{p^+} \leq \lambda_i C_{\mathrm{loc},i}(\delta) \norm{z}_{W_0}^2.
\]
Because $p^+ > 2$, this inequality does \emph{not} force $z = 0$ as $\norm{z}_{W_0} \to 0$ (since $\norm{z}_{W_0}^{p^+}$ decays faster than $\norm{z}_{W_0}^2$), which is why Lemma \ref{lem:4.3} retains a positive separation threshold $\eta > 0$. Here $C_{\mathrm{loc},i}(\delta)=C_{5,i}$ with $M=\delta$. In fact, if one take $\mathbf v_{-i}=\mathbf0$ and $0\ne\psi\in C_0^\infty(\Omega)$, then for $0<t<1$,
\begin{equation*}
J_i(t\psi;\mathbf0)\leq t^{p^-}\int_\Omega\frac{|\nabla\psi|^{p(x)}}{p(x)}dx-\lambda_i t^{q_i^+}\int_\Omega\frac{|\psi|^{q_i(x)}}{q_i(x)}dx<0
\end{equation*}
for sufficiently small $t$, since $q_i^+<p^-$ and the second integral is positive. Thus $J_i(0;\mathbf0)=0$ cannot be the minimum. If $w_i$ is a minimizer given by Lemma \ref{lem:4.2}, so are $a_i=|w_i|$ and $-a_i$, since $|\nabla |w_i||=|\nabla w_i|$ almost everywhere, and they are distinct for every $\lambda_i>0$.
\end{remark}

\medskip

\begin{lemma}\label{lem:4.5}
Under Assumption \ref{ass:4.1}, fix $i \in \{1,\dots,n\}$ and consider a closed ball $B_M^{W_0}$ with $M>0$. Let $S_i : \big(B_M^{W_0}\big)^{n-1} \to W_0^{1,\px}(\Omega)$ be a selection map assigning to each $\mathbf{v}_{-i} \in \big(B_M^{W_0}\big)^{n-1}$ a minimizer $u_i = S_i(\mathbf{v}_{-i}) \in \mathcal{S}_i(\mathbf{v}_{-i})$. Whenever $\mathbf{v}_{-i}^{(k)} \rightharpoonup \mathbf{v}_{-i}$ weakly in $\big(W_0^{1,\px}(\Omega)\big)^{n-1}$ with $v_j^{(k)}, v_j \in B_M^{W_0}$ for all $j \neq i$, every subsequence of minimizers $u_i^{(k)}\in\mathcal S_i(\mathbf v_{-i}^{(k)})$ has a further subsequence converging strongly to a minimizer at $\mathbf v_{-i}$. If $\mathcal{S}_i(\mathbf{v}_{-i})$ is a singleton $\{u_i\}$, we have $S_i(\mathbf{v}_{-i}^{(k)}) \to u_i$ strongly in $W_0^{1,\px}(\Omega)$ as $k \to \infty$.
\end{lemma}

\begin{proof}
Let $\mathbf{v}_{-i}^{(k)} = (v_j^{(k)})_{j \neq i} \rightharpoonup \mathbf{v}_{-i} = (v_j)_{j \neq i}$ in $\big(W_0^{1,\px}(\Omega)\big)^{n-1}$ with $v_j^{(k)}, v_j \in B_M^{W_0}$, and take $u_i^{(k)}\in\mathcal S_i(\mathbf v_{-i}^{(k)})$, which includes the choice $u_i^{(k)} := S_i(\mathbf{v}_{-i}^{(k)})$.
We start with the boundedness of $\{u_i^{(k)}\}$. Since $\norm{v_j^{(k)}}_{W_0} \leq M$ for every $j \neq i$ and $q_i^+ < p^-$, the a priori bound \eqref{eq:4.2} implies that $\{u_i^{(k)}\}$ is bounded in $W_0^{1,\px}(\Omega)$. In particular, there exists $\widetilde{M}_i > 0$ independent of $k$ such that $\norm{u_i^{(k)}}_{W_0} \leq \widetilde{M}_i$ for all $k$. Indeed, if a subsequence of norms tended to infinity, division of \eqref{eq:4.2} by $\norm{u_i^{(k)}}_{W_0}^{p^--1}$ along it would give $1\leq 0$ in the limit. Since $W_0^{1,\px}(\Omega)$ is reflexive, every subsequence of $\{u_i^{(k)}\}$ admits a further subsequence (not relabeled) such that $u_i^{(k)} \rightharpoonup \hat{u}_i$ in $W_0^{1,\px}(\Omega)$ for some $\hat{u}_i \in W_0^{1,\px}(\Omega)$.
On the other hand, by \eqref{eq:4.1} evaluated at $u_i^{(k)}$ and $\mathbf{v}_{-i}^{(k)}$, for every $\varphi \in W_0^{1,\px}(\Omega)$ we have
\begin{align*}
\langle\mathcal{A}(u_i^{(k)})\rangle {\varphi} &= \lambda_i \int_{\Omega} |u_i^{(k)}|^{q_i(x)-2}u_i^{(k)} \varphi dx+ \sum_{j \neq i} \int_{\Omega} \alpha_{ij}(x) |v_j^{(k)}|^{r_{ij}(x)-2}v_j^{(k)} \varphi dx.
\end{align*}
Using the compact embeddings $W_0^{1,\px}(\Omega) \hookrightarrow\hookrightarrow L^{q_i(\cdot)}(\Omega)$ and $W_0^{1,\px}(\Omega) \hookrightarrow\hookrightarrow L^{r_{ij}(\cdot)}(\Omega)$ for each $j \neq i$, we have $u_i^{(k)} \to \hat{u}_i$ in $L^{q_i(\cdot)}(\Omega)$ and $v_j^{(k)} \to v_j$  in $L^{r_{ij}(\cdot)}(\Omega)$. By continuity of the Nemytskii maps $s \mapsto |s|^{q_i(\cdot)-2}s$ from $L^{q_i(\cdot)}(\Omega)$ to $L^{q_i'(\cdot)}(\Omega)$ and $t \mapsto |t|^{r_{ij}(\cdot)-2}t$ from $L^{r_{ij}(\cdot)}(\Omega)$ to $L^{r_{ij}'(\cdot)}(\Omega)$, together with $\alpha_{ij} \in L^\infty(\Omega)$, the right-hand side converges strongly in $\left(W_0^{1,\px}(\Omega)\right)^*$ to
\[
\lambda_i |\hat{u}_i|^{q_i(\cdot)-2}\hat{u}_i + \sum_{j \neq i} \alpha_{ij} |v_j|^{r_{ij}(\cdot)-2}v_j.
\]
We let $F_k$ and $F$ for these right-hand sides and their limit, respectively. Then for $z_k=u_i^{(k)}-\hat u_i \rightharpoonup 0$ we have
\[
|\langle F_k, z_k \rangle|\leq \norm{F_k-F}_{(W_0^{1,\px}(\Omega))^*}\norm{z_k}_{W_0}+|\langle F, z_k \rangle|\longrightarrow 0.
\]
The first term tends to zero by boundedness of $z_k$, and the second by weak convergence. Letting $\varphi=z_k$ therefore gives
\[
\lim_{k \to \infty} \langle\mathcal{A}(u_i^{(k)}), u_i^{(k)} - \hat{u}_i \rangle = 0.
\]
Since $u_i^{(k)} \rightharpoonup \hat{u}_i$ weakly in $W_0^{1,\px}(\Omega)$, we also have $\lim_{k \to \infty} \langle\mathcal{A}(\hat{u}_i), u_i^{(k)} - \hat{u}_i\rangle = 0$, and hence
\[
\lim_{k \to \infty} \langle\mathcal{A}(u_i^{(k)}) - \mathcal{A}(\hat{u}_i), u_i^{(k)} - \hat{u}_i \rangle = 0.
\]
The $(S_+)$ property of $\mathcal{A}$ then yields $u_i^{(k)} \to \hat{u}_i$ strongly in $W_0^{1,\px}(\Omega)$. Now, passing to the limit $k \to \infty$ in the weak formulation for $u_i^{(k)}$ shows that $\hat{u}_i$ solves \eqref{eq:4.1} for $\mathbf{v}_{-i}$. To identify $\hat u_i$ as a minimizer, fix any $w\in W_0^{1,\px}(\Omega)$, and write, for each $k$,
\[
J_i(u_i^{(k)};\mathbf v_{-i}^{(k)})\leq J_i(w;\mathbf v_{-i}^{(k)}).
\]
Then strong convergence in $W_0^{1,\px}(\Omega)$ gives convergence of the two integrals on the diagonal, whereas the cross-terms converge by the dual convergence and boundedness of $u_i^{(k)}$. Thus we obtain
\[
J_i(\hat u_i;\mathbf v_{-i})\leq J_i(w;\mathbf v_{-i}).
\]
Since $w$ was arbitrary, $\hat u_i\in\mathcal S_i(\mathbf v_{-i})$, which proves the subsequence assertion. If $\mathcal{S}_i(\mathbf{v}_{-i}) = \{u_i\}$ is a singleton, then $\hat{u}_i = u_i$. As this holds along a subsequence of every subsequence, the full sequence satisfies $S_i(\mathbf{v}_{-i}^{(k)}) \to u_i$ strongly in $W_0^{1,\px}(\Omega)$.
\end{proof}

\medskip

Now we are ready to present and prove the main result for \eqref{eq:1.1}.

\begin{theorem}\label{thm:4.6}
Suppose Assumption \ref{ass:4.1} holds. Let $R \geq n$ be chosen large enough that for each $i \in \{1,\dots,n\}$,
\begin{equation}\label{eq:4.5}
\left( \sum_{j \neq i} 2 C_{3,ij} \norm{\alpha_{ij}}_{L^\infty} \left(R^{r_{ij}^+ - 1} + R^{r_{ij}^- - 1}\right) \right)^{\frac{1}{p^- - 1}} \leq \frac{R}{n},
\end{equation}
and that for each $i \in \{1,\dots,n\}$, the parameter $\lambda_i > 0$ satisfies
\begin{equation}\label{eq:4.6}
C_{2,i} q_i^- \lambda_i \left(R^{q_i^+-1}+R^{q_i^--1}\right)
\leq \frac{1}{2}\left(\frac{R}{n}\right)^{p^--1},
\end{equation}
where $C_{2,i}$ and $C_{3,ij}$ are the constants chosen in \eqref{eq:4.2aa} of Lemma \ref{lem:4.2}. Then for every $\mathbf{v} \in B_R$ and every $i \in \{1,\dots,n\}$, the minimizer set $\mathcal{S}_i(\mathbf{v}_{-i})$ is contained in $B_{R/n}^{W_0}$. Moreover, the $n \times n$ Dirichlet system \eqref{eq:1.1} admits at least one weak solution $\mathbf{u}^* = (u_1^*,\dots,u_n^*) \in B_R$.
Such an $R$ exists for every choice of $\lambda_i>0$.

Additionally, let $I$ be a nonempty subset of $\{1,\dots,n\}$, and suppose that for each $i\in I$ we have, almost everywhere in $\Omega$,
\begin{equation}\label{eq:4.6c}
\alpha_{ij}\geq 0 \quad (j\in I,\ j \neq i),\quad \alpha_{ij}=0\quad (j\notin I).
\end{equation}
Then the solution can be chosen with $u_i^*\geq 0$ and $u_i^* \not \equiv 0$ for each $i\in I$. In particular, when all coupling weights are nonnegative, every component can be taken nonnegative and nonzero.
\end{theorem}

\begin{proof}
We define the operator $\Phi : B_R \to X_n$ using the row-sum functionals \eqref{eq:3.7} of the $n \times n$ energy matrix $A$. By Remark \ref{rem:4.4}, a row can have two minimizers at zero input. For this step we also freeze the self-reaction at $v_i$, leaving every cross-term unchanged. The auxiliary row is then 
\begin{equation}\label{eq:4.6a}
\widehat J_i(w;\mathbf v)= \int_\Omega\frac{|\nabla w|^{p(x)}}{p(x)}dx -\lambda_i\int_\Omega |v_i|^{q_i(x)-2}v_i w dx
+\sum_{j\neq i}\mathcal E_{ij}(w,v_j).
\end{equation}
Then $\widehat J_i$ is strictly convex, amd is unique minimizer $u_i=\widehat S_i(\mathbf v)$ is given by the inverse of $\mathcal A$ applied to the right-hand side below. For every $\varphi\in W_0^{1,\px}(\Omega)$,
\[
\langle \mathcal A(u_i),\varphi\rangle=\lambda_i\int_\Omega |v_i|^{q_i(x)-2}v_i\varphi dx+
\sum_{j\neq i}\int_\Omega\alpha_{ij}(x)|v_j|^{r_{ij}(x)-2}v_j\varphi dx.
\]
When $u_i=v_i$, this is precisely \eqref{eq:4.1}. If we set
\[
\Phi(\mathbf{v}) := \left(\widehat S_1(\mathbf v), \widehat S_2(\mathbf v), \dots, \widehat S_n(\mathbf v)\right)
\quad \text{for } \mathbf{v} = (v_1,\dots,v_n) \in B_R,
\]
then $\Phi$ is well-defined and single-valued on $B_R$.\\

\textbf{Step 1.}
Let $\mathbf{v} = (v_1,\dots,v_n) \in B_R$, so 
\[
\norm{v_j}_{W_0} \leq \norm{\mathbf{v}}_{X_n} \leq R
\]
for each $j = 1,\dots,n$, and choose $u_i\in\mathcal S_i(\mathbf v_{-i})$ for each $i\in\{1,\dots,n\}$. We first estimate the original row minimizers.\\
If $\norm{u_i}_{W_0} \leq 1$, then since $R \geq n$ we have
\[
\norm{u_i}_{W_0} \leq 1 \leq \frac{R}{n}.
\]
If $\norm{u_i}_{W_0} > 1$, testing \eqref{eq:4.1} with $\varphi = u_i$ and applying \eqref{eq:3.1} together with the upper bounds obtained during the coercivity argument (of Lemma \ref{lem:4.2}) and the fact $\norm{v_j}_{W_0} \leq R$ give
\begin{align*}
\norm{u_i}_{W_0}^{p^-} &\leq C_{2,i} q_i^- \lambda_i \left(\norm{u_i}_{W_0}^{q_i^+} + \norm{u_i}_{W_0}^{q_i^-}\right)
+ \sum_{j \neq i} C_{3,ij} \norm{\alpha_{ij}}_{L^\infty} \left(R^{r_{ij}^+ - 1} + R^{r_{ij}^- - 1}\right)\norm{u_i}_{W_0}.
\end{align*}
If $\norm{u_i}_{W_0} > \frac{R}{n}$, dividing by $\norm{u_i}_{W_0} > 1$ yields
\begin{align*}
\norm{u_i}_{W_0}^{p^- - 1} &\leq C_{2,i} q_i^- \lambda_i \left(\norm{u_i}_{W_0}^{q_i^+ - 1} + \norm{u_i}_{W_0}^{q_i^- - 1}\right)
+ \sum_{j \neq i} C_{3,ij} \norm{\alpha_{ij}}_{L^\infty} \left(R^{r_{ij}^+ - 1} + R^{r_{ij}^- - 1}\right).
\end{align*}
Next, putting $t=\norm{u_i}_{W_0}$ and dividing by $t^{p^--1}$, since $q_i^\pm-p^-<0$ and $t>R/n$, we have
\[
t^{q_i^\pm-p^-}\leq (R/n)^{q_i^\pm-p^-}\leq \frac{R^{q_i^\pm-1}}{(R/n)^{p^--1}}.
\]
By \eqref{eq:4.6} the self-reaction therefore contributes at most $1/2$. By \eqref{eq:4.5} the remaining sum after division is at most $\frac12(R/(nt))^{p^--1}<1/2$, whereas the left-hand side is $1$, which suggests a contradiction. Hence every original row minimizer satisfies
\begin{equation}\label{eq:4.6ab}
\norm{u_i}_{W_0}\leq R/n.
\end{equation}
Since $2 \leq q_i^- \leq q_i^+ < p^-$ and $r_{ij}^\pm < p^-$, the exponent $p^--1$ strictly exceeds $q_i^\pm-1$ and $r_{ij}^\pm-1$. To see why one can choose $R$ for every fixed collection of $\lambda_i>0$, raise \eqref{eq:4.5} to the power $p^--1$ and divide the resulting inequality and \eqref{eq:4.6} by $R^{p^--1}$. Each term on the left tends to zero as $R\to\infty$, while the right-hand sides are positive constants. As there are only finitely many rows, one radius works for all of them.

Now set $(u_1,\dots,u_n):=\Phi(\mathbf v)$. The case $\norm{u_i}_{W_0}\leq1$ is unchanged. For $\norm{u_i}_{W_0}>1$, testing the auxiliary row equation with $u_i$ gives
\begin{align*}
\norm{u_i}_{W_0}^{p^-}&\leq C_{2,i}q_i^-\lambda_i \left(R^{q_i^+-1}+R^{q_i^--1}\right)\norm{u_i}_{W_0}+\sum_{j\neq i}C_{3,ij}\norm{\alpha_{ij}}_{L^\infty}\left(R^{r_{ij}^+-1}+R^{r_{ij}^--1}\right)\norm{u_i}_{W_0}.
\end{align*}
Here the self-reaction at $v_i$ is estimated by H\"older's inequality just as a cross-term, with $r_{ij}$ replaced by $q_i$ and $\tilde c_{ij}$ by $C_{1,i}$. Then dividing by $\norm{u_i}_{W_0}$ and applying \eqref{eq:4.6} and \eqref{eq:4.5} yields
\[
\norm{u_i}_{W_0}^{p^- - 1}\leq \frac12 \left(\frac Rn\right)^{p^--1}+\frac12 \left(\frac Rn \right)^{p^--1} =\left(\frac Rn \right)^{p^--1}.
\]
Thus \eqref{eq:4.6ab} holds in this case as well. Then summing over $i=1,\dots, n$ gives
\[
\norm{\Phi(\mathbf{v})}_{X_n} = \sum_{i=1}^n \norm{u_i}_{W_0} \leq n \cdot \frac{R}{n}= R.
\]
Hence $\Phi(B_R) \subseteq B_R$, which implies the invariance of the closed ball $B_R \subset X_n$.\\

\textbf{Step 2.}
Let $\{\mathbf{v}^{(k)}\} \subset B_R$, where $\mathbf{v}^{(k)} = (v_1^{(k)},\dots,v_n^{(k)})$. Because $X_n$ is reflexive and $\{\mathbf{v}^{(k)}\}$ is bounded, there exist a subsequence (not relabeled) and $\mathbf{v} = (v_1,\dots,v_n) \in B_R$ such that $\mathbf{v}^{(k)} \rightharpoonup \mathbf{v}$  in $X_n$. In particular, for every $i \in \{1,\dots,n\}$, $\mathbf{v}_{-i}^{(k)} \rightharpoonup \mathbf{v}_{-i}$ in $\big(W_0^{1,\px}(\Omega)\big)^{n-1}$ with
\begin{equation}\label{eq:4.6abb}
\norm{v_j^{(k)}}_{W_0}, \norm{v_j}_{W_0} \leq R \quad \text{for all } j \neq i.
\end{equation}
As argued in Lemma \ref{lem:4.5}, compactness gives $v_j^{(k)}\to v_j$ in $L^{r_{ij}(\cdot)}(\Omega)$ for $j\neq i$ and $v_i^{(k)}\to v_i$ in $L^{q_i(\cdot)}(\Omega)$. By continuity of the power maps and H\"older's inequality, the right-hand sides of the auxiliary equations converge in the dual of $W_0^{1,\px}(\Omega)$. Moreover, continuity of $\mathcal A^{-1}$ gives $\widehat S_i(\mathbf v^{(k)})\to\widehat S_i(\mathbf v)$ strongly in $W_0^{1,\px}(\Omega)$ for each $i=1,\dots,n$. Thus
\[
\norm{\Phi(\mathbf{v}^{(k)}) - \Phi(\mathbf{v})}_{X_n}
= \sum_{i=1}^n \norm{\widehat S_i(\mathbf v^{(k)})-\widehat S_i(\mathbf v)}_{W_0}
\to 0 \quad \text{as } k \to \infty,
\]
which proves relative compactness of $\Phi(B_R)$. If $\mathbf v^{(k)}\to\mathbf v$ in $X_n$, the same argument applies to the entire sequence. Therefore, $\Phi : B_R \to B_R$ is continuous and compact.\\

\textbf{Step 3.} The closed ball $B_R$ is a nonempty, bounded, closed, and convex subset of  $X_n$. By Step 1, $\Phi(B_R)\subseteq B_R$. By Step 2, $\Phi$ is continuous and $\Phi(B_R)$ is relatively compact in $X_n$. Schauder's fixed-point theorem \cite{Sch} therefore gives $\mathbf u^*\in B_R$ such that
\[
\Phi(\mathbf u^*)=\mathbf u^*.
\]
However, at $\mathbf v=\mathbf0$, all terms on the right-hand side of the auxiliary row equation vanish. Since $\mathcal A$ is injective, we have $\widehat S_i(\mathbf0)=0$ for every
$i$. Thus $\Phi(\mathbf0)=\mathbf0$, and the fixed point obtained above could be zero. Thus we need to prove the second assertion of the theorem. To do so, we construct an invariant subset of $B_R$ that excludes $\mathbf0$.

Let $\varnothing\neq I\subseteq\{1,\dots,n\}$ be the set of indices for which we seek nonnegative, nonzero components. For each $i\in I$, recall the additional hypotheses \eqref{eq:4.6c} of Theorem \ref{thm:4.6} 
\[
\alpha_{ij}\geq0 \quad (j\in I,\ j\neq i), \quad \alpha_{ij}=0 \quad (j\notin I) \quad\text{a.e. in }\Omega.
\]
Here $\alpha_{ij}$ measures the influence of component $j$ on equation $i$. The first condition ensures that nonnegative components in $I$ contribute nonnegative terms to each equation indexed by $I$.
The second prevents components outside $I$, whose signs are unknown, from affecting these equations. For example, if $n=3$ and $I=\{1,2\}$, we require
\[
\alpha_{12},\alpha_{21}\geq0,\quad \alpha_{13}=\alpha_{23}=0.
\]
while the weights $\alpha_{31}$ and $\alpha_{32}$ may have either sign.

For each $i\in I$, set the cross-states equal to zero in the original row-sum functional \eqref{eq:3.7}. The self-reaction still depends on $w$, and hence
\[
J_i(w;\mathbf0)=\int_\Omega\frac{|\nabla w|^{p(x)}}{p(x)}dx-\lambda_i\int_\Omega\frac{|w|^{q_i(x)}}{q_i(x)}dx.
\]
By Lemma \ref{lem:4.2} and Remark \ref{rem:4.4}, this functional has
a minimizer $a_i\geq0$ with $a_i\not\equiv0$. The estimate for the
original row-wise minimizers in Step 1 gives \eqref{eq:4.6ab}. Moreover, \eqref{eq:4.1} reduces to
\[
\langle\mathcal A(a_i),\varphi\rangle=\lambda_i\int_\Omega a_i^{q_i(x)-1}\varphi dx\quad\text{for every }\varphi\in W_0^{1,\px}(\Omega).
\]
Now we construct an invariant subset $K_R$ of $B_R$ that excludes $\mathbf0$. To do so, using these minimizers, we define
\begin{equation}\label{eq:4.6c}
K_R=\{\mathbf v\in B_R:v_i\geq a_i\text{ a.e. in }\Omega\text{ for every }i\in I\}.
\end{equation}
The vector $\mathbf b=(b_1,\dots,b_n)$ with $b_i=a_i$ for $i\in I$ and $b_i=0$ otherwise belongs to $K_R$ since
\[
\norm{\mathbf b}_{X_n}=\sum_{i\in I}\norm{a_i}_{W_0}\leq |I|\frac{R}{n}\leq R,
\]
where $|I|$ denotes the number of elements of $I$. Thus $K_R$ is nonempty, and $\mathbf0\notin K_R$ since $I$ is nonempty and each $a_i\not\equiv0$. Moreover, the set is bounded by $R$ and convex because convex combinations preserve the lower bounds.

To verify closedness of $K_R$, suppose that $\mathbf v^{(k)}\in K_R$ and $\mathbf v^{(k)}\to\mathbf v$ in $X_n$. Then $\mathbf v\in B_R$. For each $i\in I$, since $v_i^{(k)}\geq a_i$,
we have
\[
0\leq(a_i-v_i)^+\leq(v_i^{(k)}-v_i)^+\leq|v_i^{(k)}-v_i|.
\]
Then, using the continuous embedding $W_0^{1,\px}(\Omega)\hookrightarrow L^2(\Omega)$ and the definition of the norm on $X_n$, we obtain
\begin{align*}
\norm{(a_i-v_i)^+}_{L^2(\Omega)}\leq \norm{v_i^{(k)}-v_i}_{L^2(\Omega)}\leq C\norm{v_i^{(k)}-v_i}_{W_0}\leq C\norm{\mathbf v^{(k)}-\mathbf v}_{X_n} \longrightarrow 0.
\end{align*}
Hence $(a_i-v_i)^+=0$ almost everywhere, which implies that $v_i\geq a_i$ almost everywhere for every $i\in I$. Consequently, $\mathbf v\in K_R$, proving that $K_R$ is closed.

Let $\mathbf v\in K_R$ and $\mathbf u=\Phi(\mathbf v)$. Then by Step 1, $\mathbf u\in B_R$. It remains to show that $u_i\geq a_i$ almost everywhere for every $i\in I$. Fix $i\in I$. Since $v_i\geq a_i\geq0$ and $q_i(x)>1$, we have
\[
|v_i|^{q_i(x)-2}v_i=v_i^{q_i(x)-1}\geq a_i^{q_i(x)-1}.
\]
Furthermore, by the additional assumptions \eqref{eq:4.6c} on the coupling weights and the fact that $v_j\geq a_j\geq0$ for every $j\in I$, we obtain
\[
\sum_{j\neq i}\alpha_{ij}(x)|v_j|^{r_{ij}(x)-2}v_j=\sum_{\substack{j\in I\\j\neq i}}\alpha_{ij}(x)v_j^{r_{ij}(x)-1}\geq0.
\]
Next, subtracting the auxiliary equation for $u_i=\widehat S_i(\mathbf v)$ from the equation for $a_i$, we obtain, for every nonnegative $\varphi\in W_0^{1,\px}(\Omega)$,
\begin{align}\label{eq:4.6cd}
\langle\mathcal A(a_i)-\mathcal A(u_i),\varphi\rangle&=\lambda_i\int_\Omega\left(a_i^{q_i(x)-1}-v_i^{q_i(x)-1}\right)\varphi dx-\sum_{\substack{j\in I\\j\neq i}}\int_\Omega\alpha_{ij}(x)v_j^{r_{ij}(x)-1}\varphi dx \leq 0.
\end{align}
Set $w=a_i-u_i\in W_0^{1,\px}(\Omega)$ and consider the nonnegative test function
\[
h:=w^+=(a_i-u_i)^+=\max\{a_i-u_i,0\}.
\]
By the standard absolute-value property of Sobolev functions, i.e. $|\nabla |w||=|\nabla w|\,\,\text{a.e. in }\Omega$, we have $|w|\in W_0^{1,\px}(\Omega)$. Consequently, the identity
\[
h=w^+=\frac{w+|w|}{2}
\]
implies that $h\in W_0^{1,\px}(\Omega)$. Furthermore, applying the well-known Sobolev truncation formula to $w$ provides
\begin{align*}
\nabla h=\nabla w^+=\chi_{\{w>0\}}\nabla w=\chi_{\{a_i>u_i\}}(\nabla a_i-\nabla u_i)\quad\text{a.e. in }\Omega,
\end{align*}
which shows that $h$ is an admissible nonnegative test function in $W_0^{1,\px}(\Omega)$. Thus taking $\varphi=h$ in  \eqref{eq:4.6cd}, and applying
the pointwise monotonicity inequality \eqref{eq:3.4}
on the set $D_i=\{x\in\Omega:a_i(x)>u_i(x)\}$, we obtain
\begin{align*}
0 & \geq\langle\mathcal A(a_i)-\mathcal A(u_i),h\rangle=\int_{D_i}\left(|\nabla a_i|^{p(x)-2}\nabla a_i-|\nabla u_i|^{p(x)-2}\nabla u_i\right)\cdot(\nabla a_i-\nabla u_i)dx\\
&\geq\int_{D_i}2^{2-p(x)}|\nabla a_i-\nabla u_i|^{p(x)}dx\\
&\geq2^{2-p^+}\int_\Omega|\nabla h|^{p(x)}dx=2^{2-p^+}\rho_{\px}(\nabla h)\geq 0,
\end{align*}
where we used the fact that $\nabla h=0$ almost everywhere in $\Omega\setminus D_i$. Therefore, it follows that $\rho_{\px}(\nabla h)=0$, and hence
$\nabla h=0$ almost everywhere in $\Omega$. However, by the Poincar\'e inequality \eqref{eq:3.3a}, we obtain
\[
\norm{h}_{\px}\leq C_p\norm{\nabla h}_{\px}=0.
\]
Thus $(a_i-u_i)^+=0$ almost everywhere, which implies $u_i\geq a_i$ almost everywhere in $\Omega$. Since $i\in I$ was arbitrary and $\mathbf u\in B_R$, we conclude
that $\mathbf u=\Phi(\mathbf v)\in K_R$, which implies
\begin{align}\label{eq:4.6ce}
\Phi(K_R)\subseteq K_R.
\end{align}
By Step 2, the restriction $\Phi|_{K_R}:K_R\to K_R$ is continuous and compact, since $K_R\subseteq B_R$ and
$\Phi(K_R)\subseteq\Phi(B_R)$. Applying Schauder's fixed-point theorem to the set $K_R$, we obtain a fixed point $\mathbf u^*\in K_R$ satisfying
\[
\Phi(\mathbf u^*)=\mathbf u^*.
\]
Then by the definition of $K_R$, for every $i\in I$, it reads
\[
u_i^*\geq a_i\geq0\quad\text{a.e. in }\Omega,\quad\norm{u_i^*}_2\geq\norm{a_i}_2>0.
\]
Therefore, $u_i^*\not\equiv0$ for every $i\in I$. Since $I$ is nonempty, we conclude that $\mathbf u^*\neq\mathbf0$. In particular, if all coupling weights are nonnegative, we may
take $I=\{1,\dots,n\}$, in which case every component of the resulting fixed point is nonnegative and nonzero.
\end{proof}






\section*{Funding}
This work was supported by Athabasca University Research Incentive Account [140111 RIA].

\section*{ORCID} \url{https://orcid.org/0000-0002-6001-627X}

\end{document}